\documentclass[11pt,reqno]{amsart}
\usepackage[a4paper,margin=2.65cm]{geometry}
\usepackage{amsmath,amssymb,amsthm,graphicx}
\usepackage[T1]{fontenc}
\usepackage{lmodern}
\usepackage{microtype}
\usepackage[hidelinks]{hyperref}
\newcommand{\C}{\mathbb C}
\newcommand{\R}{\mathbb R}
\newcommand{\D}{\mathbb D}
\newcommand{\Htwo}{\mathbb H^2}
\DeclareMathOperator{\arctanh}{arctanh}

\DeclareMathOperator{\erf}{erf}
\DeclareMathOperator{\Capacity}{Cap}
\newtheorem{theorem}{Theorem}[section]

\theoremstyle{remark}

\numberwithin{equation}{section}
\title{Sharp width bounds for hyperbolic harmonic annuli}
\author{David Kalaj}
\address{Faculty of Natural Sciences and Mathematics, University of Montenegro, Podgorica, Montenegro}
\email{davidk@ac.me}
\date{}

\begin{document}

\begin{abstract}
We prove the hyperbolic Nitsche conjecture for sufficiently thin target
annuli and disprove it in general. For each fixed positive inner
geodesic radius, the critical radial map gives the exact maximal
logarithmic source width when the difference of the target radii is
sufficiently small, and equality forces radial symmetry. For every
sufficiently large finite outer geodesic radius \(b\), nonradial
harmonic diffeomorphisms exceed the critical radial width. In fact,
the maximal width has order \(\log b\) as \(b\to\infty\). The lower
bound uses maps with prescribed polynomial Hopf differential, and
the upper bound uses the nonconstant angular modes of the radial
coordinate. We also give an explicit upper bound for every pair of
target radii. Both upper bounds extend to complete simply connected
surfaces with curvature bounded above by a negative constant.
\end{abstract}

\maketitle

\section{Introduction and results}

For real numbers $0<s<t$, let
\[
 A(s,t)=\{z\in\C:s<|z|<t\},\qquad
 D_t=\{z\in\C:|z|<t\},\qquad \D=D_1.
\]
We equip the target disk with its hyperbolic metric
\begin{equation}\label{eq:metric}
 \lambda(w)|dw|=\frac{2|dw|}{1-|w|^2}.
\end{equation}
If $z=x+iy$ is a source coordinate, harmonicity means the
Euler--Lagrange equation for the Dirichlet energy
\[
 E[h]=\frac12\int\lambda(h)^2
       (|h_x|^2+|h_y|^2)\,dx\,dy,
\]
under compactly supported variations. Maps are assumed to be $C^2$
in the interior. No differentiable extension to the boundary is assumed.
We write
\[
 L=\log(1/r),\qquad 0<r<1,
\]
for the logarithmic modulus of $A(r,1)$; its conformal modulus in the
normalization used here is $L/(2\pi)$.

Nitsche~\cite{Nitsche1962} formulated the existence problem for
harmonic homeomorphisms of Euclidean annuli. After partial results
by Lyzzaik, Weitsman, and Kalaj~\cite{Lyzzaik2001,Weitsman2001,Kalaj2005},
Iwaniec, Kovalev, and Onninen obtained further results~\cite{IKO2010}
and then proved the conjecture with its radial equality
cases~\cite{IKO2011}.

For curved targets, the author  obtained necessary bounds for annuli with
radial metrics and for geodesic annuli on surfaces satisfying a
curvature bound~\cite{Kalaj2011,Kalaj2017}. Related variational
results concern Dirichlet minimizers~\cite{Kalaj2016}, the special
density \(|w|^{-2}\)~\cite{FengTang2016}, and weighted combined
energies~\cite{YTF2024,PWF2026}.

We now introduce geodesic target radii and the functions used in our
estimate. For $0<\tau<\sigma<1$, put
\begin{equation}\label{eq:parameters}
 a=2\arctanh\tau,\qquad b=2\arctanh\sigma,\qquad d=b-a,
 \qquad S(s)=\sinh s\cosh s.
\end{equation}
Set $P=S(a)$, $Q=S(b)$, and $\eta=1-P/Q$, so that $0<\eta<1$.
The error function is
$\erf x=(2/\sqrt\pi)\int_0^x e^{-u^2}\,du$.
Define
\begin{equation}\label{eq:bounds}
 \mathcal J(a,b)=\sqrt{\frac{\pi d}{2P\eta}}\,
          \erf\!\left(\sqrt{\log(Q/P)}\right).
\end{equation}

\begin{theorem}\label{thm:improved}
Every hyperbolic harmonic homeomorphism
$h:A(r,1)\to A(\tau,\sigma)$, with $0<\tau<\sigma<1$, satisfies
\begin{equation}\label{eq:improved}
 \log\frac1r<\mathcal J(a,b).
\end{equation}
\end{theorem}

This is a strict improvement of the earlier hyperbolic estimate
\cite[(4.4)]{Kalaj2011}.

Write \(L_*(a,b)\) for the supremum of the logarithmic source widths
\(L\) for which a hyperbolic harmonic homeomorphism from \(A(e^{-L},1)\)
onto \(A(\tau,\sigma)\) exists, with \(a,b,\tau,\sigma\) related by
\eqref{eq:parameters}. The critical radial width is
\begin{equation}\label{eq:radial-geodesic}
 I_{\mathrm{rad}}(a,b)=\int_a^b
 \frac{ds}{\sqrt{\sinh^2s-\sinh^2a}} .
\end{equation}
The hyperbolic Nitsche conjecture~\cite[Conjecture~2]{Kalaj2011}
asserts that \(L_*(a,b)=I_{\mathrm{rad}}(a,b)\) for all \(0<a<b\).
Fix the inner radius \(a>0\). Theorem~\ref{thm:sharp-thin} proves
this equality when \(b-a\) is sufficiently small.
Theorem~\ref{thm:growth} gives counterexamples for every sufficiently
large finite \(b\), with the target annulus compactly contained in the disk.

\begin{theorem}\label{thm:sharp-thin}
For each \(a>0\) there is a number \(d_0(a)>0\) with the following
property. If \(0<b-a<d_0(a)\), a hyperbolic harmonic homeomorphism
from \(A(e^{-L},1)\) onto \(A(\tau,\sigma)\) exists if and only if
\[
  0<L\le I_{\mathrm{rad}}(a,b).
\]
At \(L=I_{\mathrm{rad}}(a,b)\), every such map is the critical radial
diffeomorphism up to rotations, a reflection, and interchange of the
source ends.
\end{theorem}

For \(a>0\), one may take
\begin{equation}\label{eq:thin-threshold}
  d_0(a)
  = \frac{\sinh^2(2a)}{8\,\sinh(4a+4)}
    \sqrt{\frac{\sinh(2a+2)}{4\sinh(2a+2)+\sinh(2a)}}.
\end{equation}

\begin{theorem}\label{thm:growth}
Fix \(a>0\). For every sufficiently large finite \(b\), there is a
nonradial hyperbolic harmonic diffeomorphism
\(h:A(e^{-L},1)\to A(\tau,\sigma)\) whose source width \(L\) satisfies
\[
  I_{\mathrm{rad}}(a,b)<L\le L_*(a,b).
\]

There is an absolute constant \(C>0\) such that
\begin{equation}\label{eq:log-upper}
 L_*(a,b)\le \sqrt{\frac{2}{S(a)}}+C\log(2+b-a)
 \qquad(0<a<b).
\end{equation}
There is a constant \(c(a)>0\) such that
\begin{equation}\label{eq:log-lower}
 L_*(a,b)\ge c(a)\log b
 \qquad\text{for all sufficiently large } b.
\end{equation}
\end{theorem}

For fixed \(a>0\), the radial width in \eqref{eq:radial-geodesic}
has a finite limit as \(b\to\infty\), while \eqref{eq:log-upper} and
\eqref{eq:log-lower} show that \(L_*(a,b)\) grows like \(\log b\)
up to positive multiplicative constants depending on \(a\). The
divergence of \(L_*(a,b)\) alone also follows by restricting
a Collin--Rosenberg harmonic diffeomorphism \(\C\to\Htwo\) to the
preimages of target annuli and comparing capacities~\cite{CR2010}.

Section~\ref{sec:explicit} gives the explicit width bound of
Theorem~\ref{thm:improved}. In Section~\ref{sec:sharp-thin} we prove
sharpness and rigidity for thin targets (Theorem~\ref{thm:sharp-thin})
by comparing the mean target radius on each source circle with the
critical radial profile. Section~\ref{sec:log-growth} proves the
logarithmic upper and lower bounds of Theorem~\ref{thm:growth}.
In Section~\ref{sec:negative-curvature} we extend the explicit and
logarithmic upper bounds to complete simply connected surfaces with
curvature bounded above by a negative constant.

\section{The explicit width bound}\label{sec:explicit}

Use flat cylinder coordinates \(z=r e^{t+i\theta}\), with \(0<t<L\)
and \(\theta\) taken modulo \(2\pi\). The source automorphism
\(z\mapsto r/z\) interchanges the ends, and a target reflection
reverses the angular degree. Apply these as needed so that the
ends correspond in increasing radial order and the angular degree
is \(1\). Write \(R=2\arctanh|h|\) for the target geodesic radius
and lift the target angle to a real function \(\Theta\) on
\((0,L)\times\mathbb R\), so that
\(h=\tanh(R/2)e^{i\Theta}\). The degree condition gives
\(\Theta(t,\theta+2\pi)=\Theta(t,\theta)+2\pi\).

Let \(\rho=|z|=re^t\) denote the Euclidean radius in the source.
Since \(d\rho=\rho\,dt\), the Euclidean metric of the annulus becomes
\[
 |dz|^2=d\rho^2+\rho^2d\theta^2=\rho^2(dt^2+d\theta^2).
\]
For a scalar function \(v(\rho,\theta)\), put
\(u(t,\theta)=v(re^t,\theta)\). The chain rule gives
\(u_t=\rho v_\rho\) and \(u_{tt}=\rho^2v_{\rho\rho}+\rho v_\rho\).
Thus the Euclidean Laplacian in polar coordinates is
\[
 \Delta_z v
 =v_{\rho\rho}+\frac{1}{\rho}v_\rho+\frac{1}{\rho^2}v_{\theta\theta}
 =\frac{1}{\rho^2}(u_{tt}+u_{\theta\theta}).
\]
The term \(v_\rho/\rho\) comes from differentiating the factor
\(\rho\) in \(u_t\). Likewise,
\(|\nabla_z v|^2=\rho^{-2}(u_t^2+u_\theta^2)\).
We use \(\Delta u=u_{tt}+u_{\theta\theta}\) and
\(\nabla u=(u_t,u_\theta)\) for the flat metric \(dt^2+d\theta^2\)
on the cylinder.

In the Dirichlet energy the factor \(\rho^{-2}\) from each squared
gradient cancels the factor \(\rho^2\) in
\(dx\,dy=\rho^2\,dt\,d\theta\). The target metric
\(dR^2+\sinh^2 R\,d\Theta^2\) therefore gives, on any compact
subcylinder \(K\),
\[
 E_K[h]=\frac12\int_K
   \bigl(|\nabla R|^2+\sinh^2 R\,|\nabla\Theta|^2\bigr)\,dt\,d\theta .
\]
For \(\varphi\) smooth and supported in the interior of \(K\), take
\(R_\varepsilon=R+\varepsilon\varphi\) and keep \(\Theta\) fixed.
Since \(\tfrac12\frac{d}{ds}\sinh^2s=S(s)\), the first variation is
\[
 0=\int_K \bigl(\nabla R\cdot\nabla\varphi
       +S(R)|\nabla\Theta|^2\varphi\bigr)\,dt\,d\theta .
\]
Integration by parts gives the radial equation
\begin{equation}\label{eq:radial-pde}
 q:=\Delta R=R_{tt}+R_{\theta\theta}
   =S(R)(\Theta_t^2+\Theta_\theta^2)\ge0 .
\end{equation}

The radial limits at the two ends are uniform in \(\theta\).
Indeed, for \(0<\varepsilon<(b-a)/2\), the closed target annulus of
geodesic radii \([a+\varepsilon,b-\varepsilon]\) has compact preimage
by properness. A sufficiently small collar of either source end
therefore misses this preimage. Each collar is connected, so the
chosen correspondence of ends puts its image in \(a<R<a+\varepsilon\)
near \(t=0\) and in \(b-\varepsilon<R<b\) near \(t=L\).
For a periodic function \(f\) write
\(\langle f\rangle=(2\pi)^{-1}\int_0^{2\pi} f\,d\theta\), and set
\(m(t)=\langle R(t,\cdot)\rangle\). The uniform limits give the
continuous extension \(m(0)=a\), \(m(L)=b\).

For \(0<t<L\), interior \(C^2\) regularity allows us to differentiate
twice under the angular integral, giving \(m''(t)=\langle R_{tt}\rangle\).
Since \(R_\theta(t,2\pi)=R_\theta(t,0)\) by periodicity of \(R\),
averaging \eqref{eq:radial-pde} gives
\[
 \langle q\rangle
 =\langle R_{tt}\rangle+
   \frac{R_\theta(t,2\pi)-R_\theta(t,0)}{2\pi}=m''(t).
\]
The increment of the angle lift gives
\(\langle\Theta_\theta\rangle=
(\Theta(t,2\pi)-\Theta(t,0))/(2\pi)=1\).
Applying Cauchy--Schwarz on this circle to
\(\sqrt{S(R)}\,\Theta_\theta\) and \(1/\sqrt{S(R)}\) yields
\[
 1=\langle\Theta_\theta\rangle^2
 \le\langle S(R)\Theta_\theta^2\rangle
     \left\langle \frac{1}{S(R)}\right\rangle .
\]
The radial equation gives
\(\langle S(R)\Theta_\theta^2\rangle\le\langle q\rangle=m''(t)\),
and \(S(R)\ge S(a)=P>0\) since \(S\) is increasing. Hence
\begin{equation}\label{eq:weighted}
 m''(t)\ge\left\langle \frac{1}{S(R(t,\cdot))}\right\rangle^{-1}
 \ge P .
\end{equation}
By convexity the secant slopes \((m(t)-a)/t\) are nondecreasing
in \(t\). They are positive and, for \(0<t<t_0<L\), bounded above
by \((m(t_0)-a)/t_0\). Their limit as \(t\downarrow0\) is therefore
the finite right derivative \(m'(0+)\ge0\).
Integrating \(m''\ge P\) from an interior point and letting that
point decrease to zero gives \(m'(t)\ge m'(0+)+Pt>0\).
A second integration yields
\[
 m(t)-a\ge m'(0+)t+\tfrac12 Pt^2 .
\]
Taking \(t\uparrow L\) gives the preliminary width bound
\(L\le\sqrt{2d/P}\). To sharpen it we estimate the angular mean
in \eqref{eq:weighted} using both target radii.

Let $g(s)=1/S(s)$ for $s>0$. Since
$S'(s)=\cosh(2s)$ and $S''(s)=4S(s)$, we have
\begin{equation}\label{eq:convex}
 g''(s)=\frac{2(S'(s))^2-S(s)S''(s)}{S(s)^3}
       =\frac{2+4S(s)^2}{S(s)^3}>0.
\end{equation}
Fix \(t\in(0,L)\). By strict convexity, the graph of \(g\) lies
below its chord at each interior point of \([a,b]\). Since
\(a<R(t,\theta)<b\), this gives, for every \(\theta\),
\[
 \frac1{S(R(t,\theta))}
 <\frac{b-R(t,\theta)}{dP}+\frac{R(t,\theta)-a}{dQ}.
\]
The right-hand side is affine in \(R(t,\theta)\), so averaging over
\(\theta\) replaces \(R(t,\theta)\) there by its mean \(m=m(t)\).
Thus
\[
 \frac1{2\pi}\int_0^{2\pi}\frac{d\theta}{S(R)}
 <\frac{b-m}{dP}+\frac{m-a}{dQ}
 =\frac1P\left(1-\eta\frac{m-a}{d}\right).
\]
Together with \eqref{eq:weighted}, this proves
\begin{equation}\label{eq:H}
 m''>H(m),\qquad
 H(s)=\frac{P}{1-\eta(s-a)/d}\quad (a\le s\le b).
\end{equation}

Multiplying \eqref{eq:H} by $m'$,
integrating from an interior point, and letting that point tend to
zero gives
\begin{equation}\label{eq:first-integral-mean}
 (m')^2>2\int_a^mH(s)\,ds
 =-\frac{2Pd}{\eta}
       \log\left(1-\eta\frac{m-a}{d}\right).
\end{equation}
The strict inequality persists because the strict differential
inequality is integrated over an interval of positive length.

Changing the integration variable from $t$ to $m$ now gives
\begin{equation}\label{eq:quadrature}
 L<\int_a^b
 \frac{ds}{\sqrt{-\frac{2Pd}{\eta}
          \log(1-\eta(s-a)/d)}}.
\end{equation}
Put $u=-\log(1-\eta(s-a)/d)$. The integral becomes
\[
 \sqrt{\frac{d}{2P\eta}}
 \int_0^{\log(Q/P)}e^{-u}u^{-1/2}\,du
 =\sqrt{\frac{\pi d}{2P\eta}}\,
       \erf\!\sqrt{\log(Q/P)}=\mathcal J(a,b).
\]
Because \(H(s)>P\) for \(a<s<b\), the integrand in
\eqref{eq:quadrature} is strictly smaller than
\((2P(s-a))^{-1/2}\), whose integral yields the earlier bound
\cite[(4.4)]{Kalaj2011}. This proves Theorem~\ref{thm:improved}
and the strict improvement.

\begin{figure}[t]
 \centering
 \includegraphics[width=.86\textwidth]{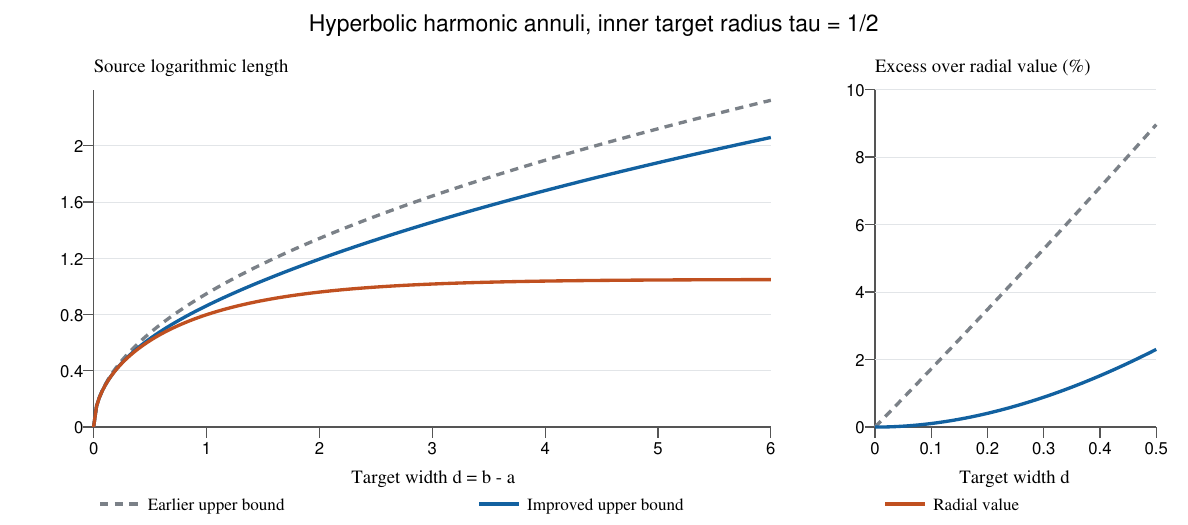}
 \caption{Source widths for fixed inner Euclidean target radius
 \(\tau=1/2\), so \(a=\log 3\). The critical radial curve is attained.
 The other curves are the bound \(\mathcal J\) and the earlier
 bound from~\cite[(4.4)]{Kalaj2011}.}
 \label{fig:comparison}
\end{figure}

The inequality \(H(s)<S(s)\) for \(a<s<b\) also gives
\(I_{\mathrm{rad}}(a,b)<\mathcal J(a,b)\), by comparison with
\eqref{eq:radial-geodesic}. Figure~\ref{fig:comparison} shows
the critical radial width and both explicit upper bounds for
one fixed inner radius.

\section{Radial optimality for thin annuli}\label{sec:sharp-thin}

\begin{proof}[Proof of Theorem~\ref{thm:sharp-thin}]
Put \(d=b-a\) and \(P=S(a)\). From \eqref{eq:weighted} we
have \(m''\ge P\), hence \(L^2\le 2d/P\).
The maximum principle for the subharmonic function \(R\) on the
cylinder gives \(a\le R(t,\theta)\le a+dt/L\), using the uniform
radial limits at the two ends.

Let \(s\) solve \(s''=S(s)\) with \(s(0)=a\) and \(s'(0)=0\).
Its first integral is
\[
 (s')^2=2\int_a^{s(t)}S(r)\,\mathrm d r
       =\sinh^2s(t)-\sinh^2a.
\]
It is increasing for \(t>0\), and its time to reach \(b\) is
\(I_{\mathrm{rad}}(a,b)\). It gives a harmonic diffeomorphism of
that length. With initial velocity \(v\ge0\), the same radial
equation instead gives the length
\[
 \int_a^b (v^2+\sinh^2 s-\sinh^2 a)^{-1/2}\,\mathrm d s .
\]
This decreases continuously from \(I_{\mathrm{rad}}(a,b)\) to zero
as \(v\) increases from zero to infinity, so all shorter lengths
are realized by radial diffeomorphisms.

To compare a general map with \(s\), assume \(d<d_0(a)\).
Set \(Q_0=S(a+1)\) and \(D_0=S'(a+1)\). Using
\(\sinh(4a+4)=4Q_0D_0\) in \eqref{eq:thin-threshold} gives
\[
  4D_0 d_0(a)=\frac{P^2}{2\sqrt{Q_0(P+4Q_0)}}<P,
\]
since \(Q_0>P\). As \(D_0=\cosh(2a+2)>2P\), it follows that
\(d<P/(4D_0)<1/8\). In particular \(a+2d<a+1\). The mean value
theorem and monotonicity of \(S'\) give
\[
  S(a+2d)\le P+2dD_0<\tfrac32 P.
\]
By the first integral, the time taken by \(s\) to reach \(a+2d\)
is at least \(2\sqrt{d/S(a+2d)}>\sqrt{2d/P}\ge L\). Thus \(s\)
is defined on \([0,L]\) and \(s(t)\le a+2d\) there.

Define
\[
 \kappa(t)=\int_0^1 S'\bigl(s(t)+v(m(t)-s(t))\bigr)\,\mathrm d v
\]
and let \(K\) solve \(K''=\kappa K\) with \(K(L)=0\) and \(K'(L)=-1\).
Since \(\kappa\ge0\), \(K\) is positive on \([0,L)\) and is decreasing.
Indeed, \(K\) is positive just to the left of \(L\) and \(K''\ge0\)
as long as \(K\) is positive, so \(K'\le-1\) on that interval.
The initial interval therefore extends to \(0\). The quotient
\(K(t)/(L-t)\) extends continuously to \(1\) at \(L\) and is bounded
on \([0,L]\). Integrating
\((K(m-s)'-K'(m-s))'=K(m''-S(m))\) gives
\begin{equation}\label{eq:thin-adjoint}
 b-s(L)
 =K(0)m'(0+)+\int_0^L K(t)\bigl(m''(t)-S(m(t))\bigr)\,\mathrm d t.
\end{equation}
Here \((L-t)m'(t)\le b-m(t)\) by convexity, so the boundary term
\(K(t)m'(t)\) tends to zero as \(t\uparrow L\). The same endpoint
calculation gives
\[
 \int_0^L (L-t)m''(t)\,\mathrm d t=d-Lm'(0+)<\infty.
\]

Set \(\rho=R-m\) and \(\psi=\Theta-\theta\), both periodic in
\(\theta\), and introduce the weighted norms
\[
 X^2=\int_0^L K\langle\rho^2\rangle\,\mathrm d t,\qquad
 Y^2=\int_0^L K\langle|\nabla\psi|^2\rangle\,\mathrm d t,\qquad
 Z^2=\int_0^L K\langle|\nabla\rho|^2\rangle\,\mathrm d t .
\]
We have \(|\rho|\le d\) and \(Y<\infty\), since
\(|\nabla\psi|^2\le 2|\nabla\Theta|^2+2\) and
\(\langle|\nabla\Theta|^2\rangle\le m''/P\).
The identity \(\Delta(\rho^2)=2\rho\Delta\rho+2|\nabla\rho|^2\)
gives
\begin{equation}\label{eq:thin-weighted-energy}
 Z^2=\frac12\int_0^L K''\langle\rho^2\rangle\,\mathrm d t
             -\int_0^L K\langle\rho\Delta\rho\rangle\,\mathrm d t.
\end{equation}
To justify this at the cylinder ends, integrate first against
\(K\chi_\varepsilon\), where \(0\le\chi_\varepsilon\le1\) vanishes
within distance \(\varepsilon\) of the ends and equals one at distance
at least \(2\varepsilon\). Choose its first and second derivatives
bounded by constants times \(\varepsilon^{-1}\) and
\(\varepsilon^{-2}\), respectively. The terms with derivatives of
\(\chi_\varepsilon\) are integrals of
\((2K'\chi_\varepsilon'+K\chi_\varepsilon'')\langle\rho^2\rangle\).
They tend to zero at the inner end since \(|\rho|\le dt/L\), and
at the outer end since \(\rho\to0\) uniformly, \(K(L)=0\), and \(K'\)
is bounded. The main terms are integrable because
\(\langle|\Delta\rho|\rangle\le2m''\), using \(\Delta R\ge0\).
Fatou's lemma gives \(Z<\infty\), and dominated convergence then
gives \eqref{eq:thin-weighted-energy}.

For almost every \(\theta\), \(\rho_t(\cdot,\theta)\) is square
integrable near \(0\) because \(Z<\infty\) and \(K(0)>0\).
The limit \(\rho(0,\theta)=0\) and Cauchy--Schwarz give
\(\rho(t,\theta)^2\le t\int_0^t|\rho_t(u,\theta)|^2\,\mathrm d u\).
Since \(K\) decreases, interchanging the two integrations yields
\begin{equation}\label{eq:thin-poincare}
 X^2\le \frac{L^2}{2}Z^2.
\end{equation}
Since \(R\le a+d\) and \(m,s\le a+2d<a+1\), we have
\(S(R)\le Q_0\) and \(K''\le D_0K\). Using
\(\langle\rho\rangle=0\) and
\(\langle\rho S(R)\rangle=\langle\rho(S(R)-S(m))\rangle\ge0\)
in the radial equation gives
\[
 \begin{split}
 Z^2
 &=\frac12\int_0^L K''\langle\rho^2\rangle\,\mathrm d t
   -\int_0^L K\big\langle \rho S(R)
       (1+2\psi_\theta+|\nabla\psi|^2)\big\rangle\,\mathrm d t\\
 &\le \frac{D_0}{2}X^2+2Q_0XY+dQ_0Y^2 .
 \end{split}
\]
Together with \eqref{eq:thin-poincare} and \(L^2\le2d/P\) this implies
\[
 \left(\frac Pd-\frac{D_0}{2}\right)X^2
 \le 2Q_0XY+dQ_0Y^2 .
\]
Since \(d<P/(4D_0)\), the coefficient on the left is at least
\(P/(2d)\). Absorbing the mixed term by
\(2Q_0XY\le (P/4d)X^2+(4dQ_0^2/P)Y^2\) gives
\begin{equation}\label{eq:thin-variance}
 X\le C_a dY,\qquad
 C_a=\frac{2}{P}\sqrt{Q_0(P+4Q_0)}.
\end{equation}

Finally, \(S\) is convex and \(\langle\psi_\theta\rangle=0\). Therefore
\[
 \begin{split}
 m''-S(m)
 &=\langle S(R)\rangle-S(m)
   +2\langle(S(R)-S(m))\psi_\theta\rangle
   +\langle S(R)|\nabla\psi|^2\rangle .
 \end{split}
\]
The first term is nonnegative. Integrating the other terms against
\(K\), and using \(|S(R)-S(m)|\le D_0|\rho|\) and
\eqref{eq:thin-variance}, yields
\[
 \int_0^L K\bigl(m''-S(m)\bigr)\,\mathrm d t
 \ge (P-2D_0C_a d)Y^2\ge \frac{P}{2}Y^2,
\]
since \(4D_0C_a d_0(a)=P\) by \eqref{eq:thin-threshold}.
By \eqref{eq:thin-adjoint}, \(b\ge s(L)\), which gives the
sharp bound \eqref{eq:radial-geodesic}. At equality \(m'(0+)=0\) and
\(Y=0\), so \(\psi\) is constant. Then \(X=0\) by
\eqref{eq:thin-variance}, so \(R=m\) and the radial equation gives
\(m=s\). This proves the equality assertion.
\end{proof}

For later comparison, the same radial width is the upper bound
within the class of equivariant maps for every \(a<b\).
Such a map has \(R=U(t)\) and \(\Theta=\theta+\psi(t)\), so
\(U''=S(U)(1+(\psi')^2)\ge S(U)\). The radial coordinate of an
equivariant homeomorphism is increasing after matching the ends.
Multiplying by \(U'\) and integrating gives
\((U')^2\ge\sinh^2U-\sinh^2a\), which implies \(L\le I_{\mathrm{rad}}(a,b)\).

\section{Logarithmic growth}\label{sec:log-growth}

\subsection{Upper bound}\label{sec:growth-upper}

\begin{proof}[Upper bound in Theorem~\ref{thm:growth}]
Consider a map of source width \(L\) and its radial mean \(m\).
We show that there is an absolute bound for the length \(\ell\) of an
interval \(I=(u,u+\ell)\subset(0,L)\) on which
\[
 M\le m(t)-a\le 2M
\]
for some \(M>0\). We can assume \(\ell\ge1\). Put
\[
 J=(u+\ell/8,u+7\ell/8),\qquad
 J'=(u+\ell/4,u+3\ell/4).
\]
If \(\beta=u+7\ell/8\), convexity gives
\(m'(\beta)\le (m(u+\ell)-m(\beta))/(\ell/8)\le 8M/\ell\).
As \(m'\ge0\), it follows that
\begin{equation}\label{eq:mass}
 \int_J m''(s)\,\mathrm ds\le 8M/\ell .
\end{equation}

Let \(\rho=R-m\), so that \(\langle\rho\rangle=0\) and
\(\Delta\rho=q-m''\). Use the Green kernel on the infinite flat
cylinder with the angularly constant mode removed:
\begin{equation}\label{eq:green}
 G(v,\alpha)=\sum_{n\ne0}\frac{e^{-|n||v|}}{2|n|}e^{in\alpha}
 =-\log|1-e^{-|v|+i\alpha}|\qquad(v\ne0).
\end{equation}
The Fourier coefficients solve
\((-\partial_v^2+n^2)e^{-|n||v|}/(2|n|)=\delta_0(v)\),
where \(\delta_0\) is the unit point mass at zero. Thus the
function
\[
 U(t,\theta)=-\int_J \frac{1}{2\pi}\int_0^{2\pi}
   G(t-s,\theta-\eta)q(s,\eta)\,\mathrm d\eta\,\mathrm ds
\]
has zero angular mean and satisfies \(\Delta U=q-m''\) on \(J\).
The logarithmic kernel is locally integrable, and the integral
extends continuously to the two sides of \(J\).
The function \(H=\rho-U\) is harmonic on \(J\) and has zero angular
mean.

We estimate the harmonic part first. Since \(R-a\ge0\), on the
sides of \(J\) we have \(\langle|\rho|\rangle\le 2(m-a)\le4M\).
For each \(v\ne0\) the kernel \(G(v,\cdot)\) has mean zero and is
bounded below by \(-\log 2\), so its angular mean absolute value
is at most \(2\log 2\). Thus \(\langle|U|\rangle\) on the sides
of \(J\) is at most \(2\log 2\int_J m''\), using \(q\ge0\), and
\(\langle|H|\rangle\le C_1M\) there for an absolute \(C_1\).
Each nonzero angular Fourier coefficient of \(H\) solves
\(h_n''-n^2h_n=0\). At distance at least \(\ell/8\) from the sides
its absolute value is at most \(C_2 M e^{-|n|\ell/8}\), by the
formula for the solutions with prescribed endpoint values in
terms of hyperbolic sines. Summing over \(n\ne0\) gives
\[
 \sup_\theta |H(t,\theta)|\le C_3M e^{-\ell/8}\qquad(t\in J').
\]
Here and below the positive constants \(C_j\) are absolute.

For the forcing term, the bound
\[
 |G(v,\alpha)|\le k(v):=-\log(1-e^{-|v|})
\]
holds for \(v\ne0\), uniformly in \(\alpha\). The function \(k\) is
integrable on \(\R\), with integral
\(2\sum_{n=1}^\infty n^{-2}\), by termwise integration of its
nonnegative series. Thus \(\sup_\theta |U(t,\theta)|\le Q(t)\),
where \(Q(t)=\int_J k(t-s)m''(s)\,\mathrm ds\). By
\eqref{eq:mass}, the integral of \(m''+Q\) over \(J'\) is at most
\(C_4 M/\ell\). Since \(J'\) has length \(\ell/2\), there is
\(t_*\in J'\) with
\[
 m''(t_*)+Q(t_*)\le C_5 M/\ell^2.
\]
We conclude that
\[
 \sup_\theta |R(t_*,\theta)-m(t_*)|
 \le M\bigl(C_3e^{-\ell/8}+C_5/\ell^2\bigr).
\]
For \(\ell\) greater than a fixed absolute constant, the right-hand
side is at most \(M/2\). At this slice \(R\ge a+M/2\). By
\eqref{eq:weighted} and \(S(s)\ge s\), we then have
\[
 m''(t_*)\ge S(a+M/2)\ge M/2.
\]
This contradicts \(m''(t_*)\le C_5M/\ell^2\) for sufficiently large
\(\ell\), proving the bound on the length of \(I\).

The part of the cylinder where \(m-a\le1\) has length at most
\(\sqrt{2/S(a)}\). Partition the rest into intervals on which
\(2^j\le m-a\le2^{j+1}\) for nonnegative integers \(j\), truncating
the last interval at \(L\) if necessary. The function \(m\) is
strictly increasing, so each of these sets is an interval. Their
number is bounded by an absolute constant times \(\log(2+b-a)\),
and each has the absolute length bound just proved. The result
follows by taking the supremum over all maps.
\end{proof}

\subsection{Lower bound}\label{sec:growth-lower}

\begin{proof}[Lower bound in Theorem~\ref{thm:growth}]
Represent \(\Htwo\) by the Poincar\'e disk with origin \(0\), and
write \(B_s\) for its geodesic disk of radius \(s>0\) about \(0\).
Let \(N\ge3\) be any integer for which the regular ideal \(N\)-gon
centered at \(0\) contains \(\overline{B_a}\) in its interior. Such
an \(N\) exists for every \(a>0\), since the inradius of this polygon
is \(\operatorname{arsinh}(\cot(\pi/N))\) and tends to infinity with \(N\).

Set \(\phi(z)=z^{N-2}\). The quadratic differential
\(\phi(z)\,dz^2\) is bounded in the Poincar\'e metric of each \(D_T\).
By Wan's prescribed Hopf differential theorem \cite[Theorem~13]{Wan}, there
is an orientation-preserving harmonic diffeomorphism
\(F_T:D_T\to\mathbb H^2\) with Hopf differential \(\phi(z)\,dz^2\)
and complete \(\partial\)-energy metric. Normalize it by
\(F_T(0)=0\) and \((F_T)_z(0)>0\), using the Poincar\'e disk
coordinate. Its \(\partial\)-energy density with respect to the
Euclidean source metric is
\[
  H_T=\lambda(F_T)^2|(F_T)_z|^2 ,
\]
where \(\lambda(w)=2/(1-|w|^2)\) is the target length density.
The Hopf coefficient is
\(\phi=\lambda(F_T)^2(F_T)_z\overline{(F_T)_{\bar z}}\).
The Bochner equation is
\begin{equation}\label{eq:log-lower-bochner}
  \Delta\log H_T=2\left(H_T-\frac{|\phi|^2}{H_T}\right).
\end{equation}
In particular, the positive Jacobian gives \(H_T>|\phi|\).
The complete solution dominates a positive multiple of the squared
Poincar\'e density of \(D_T\)
\cite[Proposition~3.3, with \(w=\log(2H_T)\) and quadratic coefficient \(2\phi\)]{LiVortex}.
Thus \(H_T(z)\to\infty\) as \(|z|\to T\).

By \cite[Theorem~1.6]{LiVortex}, there is a unique harmonic embedding
\(F_\infty:\C\to\mathbb H^2\) with nonvanishing \((1,0)\)-differential, the same Hopf differential, and the above normalization.
Let \(H_\infty\) denote its \(\partial\)-energy density. If \(T>T_1>0\),
the maximum principle in \eqref{eq:log-lower-bochner} gives
\[
  H_\infty \le H_T \le H_{T_1} \quad\text{on }D_{T_1} .
\]
For the first comparison, use the blowup of \(H_T\) on \(\partial D_T\)
and boundedness of \(H_\infty\) on \(\overline{D_T}\). For the second,
use the blowup of \(H_{T_1}\) on \(\partial D_{T_1}\). In each case, a positive
interior maximum of the difference of the logarithms contradicts the
strict increase of \(x-|\phi(z)|^2/x\) for \(x>0\).

The bounds control \(|dF_T|\le 2\sqrt{H_T}\) on every compact source
disk. Since \(F_T(0)=0\), those disks also have images in a common compact
target set. Interior elliptic estimates give smooth local compactness.
Each limit retains the same normalization and Hopf differential.
Its \((1,0)\)-differential is nonzero by the lower bound
\(H_\infty\le H_T\). Uniqueness therefore yields
\(F_T\to F_\infty\) smoothly on compact subsets of \(\C\).

The \(\partial\)-energy metric of \(F_\infty\) is complete since
\(H_\infty\ge|\phi|\). By the ideal polygon theorem of Han, Tam,
Treibergs and Wan \cite[Theorem~1.1]{HanTamTreibergsWan}, its image is
an ideal \(N\)-gon. The Hopf differential is invariant under rotation
of the source by \(2\pi/N\). Uniqueness up to target isometry makes
this rotation correspond to a target isometry fixing \(0\).
Since \(\phi(0)=0\) and \((F_\infty)_z(0)>0\), differentiating at \(0\)
identifies the target isometry as rotation by \(2\pi/N\).
Hence the image is a regular ideal \(N\)-gon centered at \(0\).
By the choice of \(N\), its interior contains \(\overline{B_a}\).
Choose \(T_0>0\)
with \(F_\infty^{-1}(\overline{B_a})\subset D_{T_0}\).
For all large \(T\), the curve \(F_T(\partial D_{T_0})\) is disjoint
from \(\overline{B_a}\), by uniform convergence on the
circle. As \(F_T^{-1}(\overline{B_a})\) is connected and
contains \(0\), we have
\begin{equation}\label{eq:log-lower-inner}
  F_T^{-1}(\overline{B_a})\subset D_{T_0}.
\end{equation}

We also need a bound on the image of a disk whose radius grows with
\(T\). Put \(s=3T/4\), \(Q=s^{N-2}\), and let
\(\eta(z)=(2s/(s^2-|z|^2))^2\) be the squared Poincar\'e density
of \(D_s\). The positive function \(H_T/\eta\) attains its maximum
in \(D_s\) since it tends to zero at \(\partial D_s\).
If \(H_T\le 2Q\) at the maximum point, then the maximum ratio is
at most \(2Q/\min_{D_s}\eta=Qs^2/2\).
Otherwise \eqref{eq:log-lower-bochner}, \(|\phi|\le Q\), and
\(\Delta\log\eta=2\eta\) give at that point
\[
  \tfrac32 H_T \le \Delta\log H_T
              \le \Delta\log\eta=2\eta.
\]
Thus \(H_T\le \max(Qs^2/2,4/3)\eta\) on \(D_s\).
Since \(\eta\le C/T^2\) on \(\overline{D_{T/2}}\), integration of
\(|dF_T|\le 2\sqrt{H_T}\) along radial segments gives, for \(T\ge 1\),
\begin{equation}\label{eq:log-lower-image-growth}
  \sup_{|z|\le T/2} d_{\Htwo}(0,F_T(z))
  \le C_N T^{N/2}
\end{equation}
for a constant \(C_N>0\).

Given \(b\) sufficiently large, take \(T=(b/(2C_N))^{2/N}\).
Then \eqref{eq:log-lower-image-growth} gives
\(\overline{D_{T/2}}\subset F_T^{-1}(B_b)\).
Together with \eqref{eq:log-lower-inner}, this places the round
annulus \(A(T_0,T/2)\) inside
\[
  \Omega_T=F_T^{-1}\bigl(B_b
                      \setminus\overline{B_a}\bigr),
\]
where it separates the two boundary components of \(\Omega_T\).
For a smooth doubly connected planar domain \(\Omega\), write
\(\Capacity(\Omega)\) for the infimum of the Euclidean Dirichlet energy
over functions with trace \(1\) on the inner boundary and trace
\(0\) on the outer boundary. The logarithmic width of its round
uniformization is \(2\pi/\Capacity(\Omega)\).
Use the test function equal to \(1\) for \(|z|\le T_0\), to \(0\)
for \(|z|\ge T/2\), and linear in \(\log|z|\) in between.
Its energy on \(\Omega_T\) is \(2\pi/\log(T/(2T_0))\), so
the logarithmic width of \(\Omega_T\) is at least \(\log(T/(2T_0))\).
Composing \(F_T|_{\Omega_T}\) with a conformal uniformization of
\(\Omega_T\) gives an admissible hyperbolic harmonic diffeomorphism.
Therefore
\[
  L_*(a,b)
  \ge \log\frac{T}{2T_0}
  =\frac{2}{N}\log b-\frac{2}{N}\log(2C_N)-\log(2T_0).
\]
Once \(N\) is chosen in terms of \(a\), the last two terms are
independent of \(b\). For all sufficiently large \(b\) the right-hand
side is therefore at least \((1/N)\log b\), proving \eqref{eq:log-lower}
with \(c(a)=1/N\).
\end{proof}

For each fixed \(a\), the integral in \eqref{eq:radial-geodesic}
is bounded as \(b\to\infty\), because its integrand decays
exponentially for large \(s\). Inequality \eqref{eq:log-lower}
shows that \(I_{\mathrm{rad}}(a,b)<L_*(a,b)\) for all sufficiently
large \(b\), and the proof supplies diffeomorphisms with a strictly
larger width. The estimates leave open the exact value of
\(L_*(a,b)\) outside the thin regime, its attainment there, and
the leading coefficient of its logarithmic growth.

\section{Targets with negative curvature}\label{sec:negative-curvature}
Let $(M,g)$ be a smooth complete simply connected Riemannian surface
whose Gaussian curvature satisfies $K_g\le-\kappa^2$ for a constant
$\kappa>0$. Fix $p\in M$ and $0<a<b$. Write $d_g$ for geodesic
distance and define
\[
 B_g(p,s)=\{q\in M:d_g(p,q)<s\},\qquad
 \mathcal A_p(a,b)=\{q\in M:a<d_g(p,q)<b\}.
\]
The improved modulus estimate extends to harmonic homeomorphisms
$h:A(r,1)\to\mathcal A_p(a,b)$. Set
\[
 S_\kappa(s)=\frac{\sinh(\kappa s)\cosh(\kappa s)}{\kappa},
 \quad d=b-a,\quad P_\kappa=S_\kappa(a),\quad Q_\kappa=S_\kappa(b),
 \quad \eta_\kappa=1-\frac{P_\kappa}{Q_\kappa}.
\]
Then
\begin{equation}\label{eq:negative-curvature-bound}
 \log\frac1r<\mathcal J_\kappa(a,b)
 :=\sqrt{\frac{\pi d}{2P_\kappa\eta_\kappa}}\,
 \erf\!\sqrt{\log(Q_\kappa/P_\kappa)}.
\end{equation}
The same maps satisfy the scale-invariant logarithmic upper bound
\begin{equation}\label{eq:curvature-log}
 \log\frac1r\le\sqrt{\frac{2}{S(\kappa a)}}
               +C\log\bigl(2+\kappa(b-a)\bigr),
\end{equation}
with the absolute constant from Theorem~\ref{thm:growth}.

Indeed, Cartan--Hadamard gives global geodesic polar coordinates
$g=ds^2+G(s,\vartheta)^2d\vartheta^2$ about $p$. For each fixed
$\vartheta$, the Jacobi equation is
$G_{ss}+K_gG=0$, with $G(0,\vartheta)=0$ and
$G_s(0,\vartheta)=1$. Comparison with
$\sinh(\kappa s)/\kappa$ gives
\[
 G(s,\vartheta)\ge\frac{\sinh(\kappa s)}{\kappa},\qquad
 G_s(s,\vartheta)\ge\cosh(\kappa s),\qquad
 GG_s\ge S_\kappa(s).
\]
Both inequalities follow directly from the nonnegative forcing term
in $G_{ss}-\kappa^2G=(-K_g-\kappa^2)G$ and its integral solution
with the stated initial data. In source cylinder coordinates
$(t,\phi)$, write the lifted target coordinates as $(R,\Theta)$ and
let $m(t)=(2\pi)^{-1}\int_0^{2\pi}R(t,\phi)\,d\phi$.
The radial harmonic equation and winding number give
\[
 R_{tt}+R_{\phi\phi}
 =GG_s(R,\Theta)(\Theta_t^2+\Theta_\phi^2),\qquad
 m''\ge\left(\frac1{2\pi}\int_0^{2\pi}
                   \frac{d\phi}{S_\kappa(R)}\right)^{-1}.
\]
The angular dependence of $G$ introduces no additional term in the
radial equation. Since $1/S_\kappa$ is strictly convex, the same
chord and integration argument leading to \eqref{eq:quadrature}
proves \eqref{eq:negative-curvature-bound}.

For \eqref{eq:curvature-log}, rescale to the target metric
\(\kappa^2g\), which preserves harmonicity and multiplies the
radial coordinate and both radii by \(\kappa\). The rescaled
curvature is at most \(-1\). The same comparison now gives
\(\Delta R\ge0\) and \(m''\ge\langle 1/S(R)\rangle^{-1}\) for
the rescaled radius. These are the radial inequalities used in
Section~\ref{sec:growth-upper}. The Fourier argument for
\eqref{eq:log-upper} applies with radii \(\kappa a,\kappa b\)
and gives \eqref{eq:curvature-log}.

The unbounded-width conclusion also extends. Let
$L_*^g(p;a,b)$ be the supremum of source logarithmic lengths over
harmonic homeomorphisms onto $\mathcal A_p(a,b)$.
G\'alvez and Rosenberg \cite[Theorem~5.1]{GR2010} proved that every
surface satisfying the above hypotheses admits a harmonic
diffeomorphism $F:\C\to M$. For fixed $a$, the domains
$F^{-1}(B_g(p,b))$ exhaust $\C$ as $b\to\infty$, while
$F^{-1}(\overline{B_g(p,a)})$ is compact. Applying the same cutoff
argument as in Section~\ref{sec:growth-lower} between these two preimages
therefore gives
\begin{equation}\label{eq:negative-curvature-divergence}
 L_*^g(p;a,b)\longrightarrow\infty\qquad(b\to\infty).
\end{equation}
The global existence theorem here is the result of
G\'alvez--Rosenberg; the annular conclusion follows by restriction
and conformal uniformization.

For comparison with radial maps, assume in addition that the metric
is rotational about $p$, so that
$g=ds^2+f(s)^2d\vartheta^2$, with the smooth-pole normalization
$f(0)=0$ and $f'(0)=1$. Its critical radial length is
\[
 I_f(a,b)=\int_a^b\frac{ds}{\sqrt{f(s)^2-f(a)^2}}.
\]
The curvature condition gives $f''\ge\kappa^2f$ and
$f'^2-\kappa^2f^2\ge1$, hence
$f(a+x)\ge f(a)e^{\kappa x}$ for $x\ge0$. Consequently,
\[
 I_f(a,b)\le\int_0^\infty
       \frac{dx}{f(a)\sqrt{e^{2\kappa x}-1}}
       =\frac{\pi}{2\kappa f(a)}<\infty.
\]
Thus \eqref{eq:negative-curvature-divergence} gives failure of radial
extremality for every such rotational metric when $b$ is sufficiently
large. The same radial bound applies to equivariant twists, since
their radial equation satisfies $U''\ge f(U)f'(U)$.

\subsection*{Declaration of AI Use}
The author used ChatGPT (OpenAI) to assist with mathematical
exploration and manuscript preparation. The author takes full
responsibility for the content of the manuscript.
\section*{Acknowledgements}
 The author gratefully acknowledges financial support from the Ministry
of Education, Science and Innovation of Montenegro through the grants
\emph{``Mathematical Analysis, Optimisation and Machine Learning''} and
\emph{``Complex-analytic and geometric techniques for non-Euclidean machine
learning: theory and applications.''}


\begin{thebibliography}{99}
\bibitem{CR2010}
P.~Collin and H.~Rosenberg,
\emph{Construction of harmonic diffeomorphisms and minimal graphs},
Ann. of Math. (2) \textbf{172} (2010), no.~3, 1879--1906.
\href{https://doi.org/10.4007/annals.2010.172.1879}{doi:10.4007/annals.2010.172.1879}.

\bibitem{FengTang2016}
X.~Feng and S.~Tang, \emph{A note on the $\rho$-Nitsche conjecture},
Arch. Math. (Basel) \textbf{107} (2016), no.~1, 81--88.
\href{https://doi.org/10.1007/s00013-016-0906-2}{doi:10.1007/s00013-016-0906-2}.

\bibitem{GR2010}
J.~A.~G\'alvez and H.~Rosenberg,
\emph{Minimal surfaces and harmonic diffeomorphisms from the complex
plane onto certain Hadamard surfaces}, Amer. J. Math.
\textbf{132} (2010), no.~5, 1249--1273.
\href{https://doi.org/10.1353/ajm.2010.0001}{doi:10.1353/ajm.2010.0001}.

\bibitem{HanTamTreibergsWan}
Z.-C.~Han, L.-F.~Tam, A.~Treibergs, and T.~Wan,
\emph{Harmonic maps from the complex plane into surfaces with
nonpositive curvature},
Comm.\ Anal.\ Geom.\ \textbf{3} (1995), 85--114.
\href{https://doi.org/10.4310/CAG.1995.v3.n1.a3}{DOI}.

\bibitem{IKO2010}
T.~Iwaniec, L.~V.~Kovalev, and J.~Onninen,
\emph{Harmonic mappings of an annulus, Nitsche conjecture and its
generalizations}, Amer. J. Math. \textbf{132} (2010), no.~5, 1397--1428.
\href{https://doi.org/10.1353/ajm.2010.0000}{doi:10.1353/ajm.2010.0000}.

\bibitem{IKO2011}
T.~Iwaniec, L.~V.~Kovalev, and J.~Onninen,
\emph{The Nitsche conjecture}, J. Amer. Math. Soc. \textbf{24}
(2011), no.~2, 345--373.
\href{https://doi.org/10.1090/S0894-0347-2010-00685-6}{doi:10.1090/S0894-0347-2010-00685-6}.

\bibitem{Kalaj2005}
D.~Kalaj, \emph{On the Nitsche conjecture for harmonic mappings in
$\R^2$ and $\R^3$}, Israel J. Math. \textbf{150} (2005), 241--251.
\href{https://doi.org/10.1007/BF02762382}{doi:10.1007/BF02762382}.

\bibitem{Kalaj2011}
D.~Kalaj, \emph{Harmonic maps between annuli on Riemann surfaces},
Israel J. Math. \textbf{182} (2011), 123--147.
\href{https://doi.org/10.1007/s11856-011-0026-4}{doi:10.1007/s11856-011-0026-4}.
See also \href{https://arxiv.org/abs/1003.2744}{arXiv:1003.2744}.

\bibitem{Kalaj2016}
D.~Kalaj, \emph{Deformations of annuli on Riemann surfaces and the
generalization of Nitsche conjecture}, J. Lond. Math. Soc. (2)
\textbf{93} (2016), no.~3, 683--702.
\href{https://doi.org/10.1112/jlms/jdw014}{doi:10.1112/jlms/jdw014}.

\bibitem{Kalaj2017}
D.~Kalaj, \emph{On J.~C.~C. Nitsche type inequality for annuli on
Riemann surfaces}, Israel J. Math. \textbf{218} (2017), no.~1, 67--81.
\href{https://doi.org/10.1007/s11856-017-1459-1}{doi:10.1007/s11856-017-1459-1}.

\bibitem{LiVortex}
Q.~Li, \emph{On the uniqueness of vortex equations and its geometric
applications}, J.\ Geom.\ Anal.\ \textbf{29} (2019), 105--120.
\href{https://doi.org/10.1007/s12220-018-9981-x}{DOI}.

\bibitem{Lyzzaik2001}
A.~Lyzzaik, \emph{The modulus of the image annuli under univalent
harmonic mappings and a conjecture of Nitsche}, J. London Math. Soc.
(2) \textbf{64} (2001), no.~2, 369--384.
\href{https://doi.org/10.1112/S0024610701002460}{doi:10.1112/S0024610701002460}.

\bibitem{Nitsche1962}
J.~C.~C.~Nitsche, \emph{On the module of doubly-connected regions
under harmonic mappings}, Amer. Math. Monthly \textbf{69} (1962),
no.~8, 781--782.
\href{https://doi.org/10.2307/2310779}{doi:10.2307/2310779}.

\bibitem{PWF2026}
T.~Peng, C.~Wang, and X.~Feng, \emph{The extremal problem for weighted
combined energy and $\rho$-Nitsche type inequality}, Comput. Methods
Funct. Theory \textbf{26} (2026), 511--530.
\href{https://doi.org/10.1007/s40315-025-00597-0}{doi:10.1007/s40315-025-00597-0}.

\bibitem{Wan}
T.~Y.-H.~Wan, \emph{Constant mean curvature surface, harmonic maps,
and universal Teichm\"uller space},
J.\ Differential Geom.\ \textbf{35} (1992), 643--657.
\href{https://doi.org/10.4310/jdg/1214448260}{DOI}.

\bibitem{Weitsman2001}
A.~Weitsman, \emph{Univalent harmonic mappings of annuli and a
conjecture of J.~C.~C. Nitsche}, Israel J. Math. \textbf{124} (2001),
327--331.
\href{https://doi.org/10.1007/BF02772628}{doi:10.1007/BF02772628}.
\bibitem{YTF2024}
Y.~Yang, R.~Tang, and X.~Feng, \emph{The extremal problem for weighted
combined energy}, Arch. Math. (Basel) \textbf{122} (2024), 189--202.
\href{https://doi.org/10.1007/s00013-023-01940-4}{doi:10.1007/s00013-023-01940-4}.
\end{thebibliography}
\end{document}